\documentclass[11pt]{amsart}
\usepackage{amssymb,amsmath,epsfig,mathrsfs, enumerate, xparse}
\usepackage[nodisplayskipstretch]{setspace}
\usepackage{graphicx}
\usepackage{mathtools}
\usepackage[normalem]{ulem}
\usepackage{fancyhdr}
\usepackage{tikz}
\usepackage{esint}
\usepackage{circuitikz}
\usepackage[margin=2.5 cm]{geometry}
\usepackage{hyperref}
\hypersetup{
 colorlinks   = true,
 urlcolor     = blue,
 linkcolor    = blue,
 citecolor   = red ,
 bookmarksopen=true
}
\usepackage[noabbrev]{cleveref}

\theoremstyle{plain}
\newtheorem{thm}{Theorem}
\newtheorem{prop}{Proposition}[section]
\newtheorem{lem}[prop]{Lemma}
\newtheorem{cor}[prop]{Corollary}

\newtheorem{defi}[prop]{Definition}
\newtheorem{rmk}[prop]{Remark}

\newcommand {\R} {\mathbb{R}}

\newcommand {\N} {\mathbb{N}}

\newcommand {\p} {\partial}

\newcommand {\supp} {\text{supp}}

\DeclareMathOperator*{\esssup}{ess\,sup}

\numberwithin{equation}{section}

\allowdisplaybreaks

\begin{document}
\title[parabolic Signorini problem]{Singular set for the variable coefficients parabolic Signorini problem}
\author{Vedansh Arya}
\address{Department of Mathematics,
Indian Institute of Technology Kanpur, Kanpur, India}
\email{vedansh@iitk.ac.in}
\author{Wenhui Shi}
\address{Lehrstuhl für Angewandte Analysis, RWTH Aachen, 52056 Aachen, Germany}
\email{shi@math1.rwth-aachen.de}

\begin{abstract}
In this paper, we study the fine structure of the singular set in the parabolic Signorini problem with variable coefficients. For the zero obstacle, we assume that the coefficients are $W^{1,1}_p$, $p>n+2$. We also treat nonzero obstacles under additional regularity assumptions. Continuing our Carleman based approach initiated in \cite{AS25}, we establish the optimal growth and uniqueness of blow-ups at singular points. The key ingredient is a quantitative estimate for the negative part of the Weiss energy via spectral decomposition. 
\end{abstract}

\maketitle

\section{Introduction}
In this paper we study the singular set for the variable coefficient parabolic Signorini problem. To describe the problem let $Q_1:=B_1(0)\times (-1,0]\subseteq \R^n\times \R$ ($n\geq 2$) be the unit (lower) parabolic cylinder at $(0,0)$, $Q_1^+:=Q_1\cap\{x_n>0\}$, and $Q'_1:=Q_1\cap \{x_n=0\}$. Given an obstacle $\psi:Q'_1\rightarrow \R$, we consider the solution to the following problem
\begin{alignat}{2}
\p_t u - \p_i(a^{ij}(x,t)\p_ju)&= 0,\quad &\text{ in } Q_1^+,\label{eq:Signorini_main}\\
u\geq \psi,\quad -\p_n u \geq 0 ,\quad (u-\psi) \p_n u&=0, &\text{ on } Q'_1. \label{eq:Signorini_bdry}
\end{alignat}
Here the coefficient matrix $A(x,t)=(a^{ij}(x,t))_{i,j\in\{1,\cdots, n\}}$ is symmetric and  satisfies 
\begin{align}\label{eq:unif}
\lambda|\xi|^2 \leq \xi^T A(x,t)\xi\leq \Lambda |\xi|^2,\ \forall \xi\in \R^n
\end{align}
for some $\lambda, \Lambda>0$ and the off-diagonal condition on $Q'_1$,
\begin{align}\label{eq:off_diagonal}
a^{jn}(x',0,t)=0 \quad \forall j\in \{1,\cdots, n-1\}. 
\end{align}
The off-diagonal assumption guarantees that the thin space is invariant under the change of variable \eqref{eq:tilde_u}. We denote the contact set and the free boundary by
\begin{align*}
\Lambda_u:=\{u=\psi\}\cap Q'_1,\qquad \Gamma_u:=\p_{Q'_1}\Lambda_u.
\end{align*}
For suitable initial and boundary data, \eqref{eq:Signorini_main}--\eqref{eq:Signorini_bdry} admits a unique variational solution \cite{DL76}. The up to the boundary parabolic H\"older regularity of the solution and its spatial gradient was studied in \cite{AU,JP23} under various regularity assumptions of $A$ and $\psi$. For regularity results in the fully nonlinear setting, we refer to \cite{C22, HT22}. For the heat operator, Danielli-Garofalo-Petrosyan-To obtained the optimal $H^{3/2,3/4}$-regularity of the solution via a frequency method \cite{DGPT}. More recently, the authors developed an approach based on parabolic Carleman estimates, which allows them to obtain the optimal regularity result in the variable coefficient setting \cite{AS25}. In this paper we continue this Carleman-based approach to study the fine structure of the singular set. 

To be more precise, the frequency or Carleman approach allows us to characterize the free boundary points by its blow-up homogeneity or vanishing order. 
The regular set consists of free boundary points with $3/2$-homogeneous blow-ups. For the regularity of the regular set under various assumptions, we refer the reader to \cite{   PS14,DGPT,BSZ17,ACM19,PZ19, DS22, TL23, JP24, AS25}.  Related results for degenerate parabolic equations arising from the fractional heat operator were obtained in \cite{BDGP20}. The singular set $\Sigma(u)$ consists of $(x_0,t_0)\in \Gamma_u$, at which the contact set has zero backward density, i.e. 
    \begin{align}\label{eq:density}
		\underset{r \to 0}{lim}\frac{\mathcal H^n (\Lambda_u\cap Q_r'(x_0,t_0))}{\mathcal H^n (Q_r')}=0,
	\end{align}
and $(x_0,t_0)$ is said to be a singular point. For $A=I_n$ and $\psi\in H^{\ell, \ell/2}$ with $\ell\geq 3$, \cite{DGPT} showed that the singular points whose blow-ups have homogeneity $2m<\ell$, $m\in \N_+$, can be covered by countably many space-like $C^{1,0}$-manifolds and time-like $C^1$-manifolds. This result was extended to degenerate parabolic equations in \cite{BDGP21}.
Under the additional assumption that $\p_tu>0$, the size and fine structure of the nonregular set (which includes the singular set) have been studied in \cite{CCT26, FRRO21}.

In this paper we extend the structure theorem of \cite{DGPT} to the variable coefficient setting. We impose either of the following regularity assumptions on the coefficient matrix $A$ and obstacle $\psi$:
\begin{align}
\tag{A$_0$}\label{ass:zero_obstacle}
&A\in W^{1,1}_p(Q_1^+),\quad \psi=0, \qquad p>n+2\\
\tag{A$_s$} \label{ass:nonzero_obstacle}
& A\in H^{s,s/2}(Q_1^+)\cap W^{1,1}_p(Q_1^+),\quad \psi\in H^{s+1,(s+1)/2}(Q'_1),\quad p>n+2, \ s>1, \ s\notin \N.
\end{align}
Here $H^{s,s/2}$ denotes the parabolic H\"older space (see e.g. \cite{AS25}). We set $s=\infty$ in \eqref{ass:zero_obstacle}. To state the main result of the paper, we let $\Sigma_\kappa^d(u)$ be the singular points with vanishing order $\kappa$ and with spatial spine of dimension $d\in \{0,\cdots, n-1\}$ (see \eqref{eq:stratum} for the precise definition). We show the following structure theorem of the singular set:
\begin{thm}\label{thm:main}
Let $u\in W^{1,0}_\infty(Q_1^+)$ be a solution to
\eqref{eq:Signorini_main}--\eqref{eq:Signorini_bdry} under \eqref{eq:unif}--\eqref{eq:off_diagonal}. Assume that $A$ and $\psi$ satisfy either \eqref{ass:zero_obstacle} or \eqref{ass:nonzero_obstacle}. Let
$\kappa=2m<s+1$, $m\in\mathbb N_+$. Then for $d\in \{0,\cdots, n-2\}$, $\Sigma_\kappa^d(u)$ is contained in a countable union of $(d+1)$-dimensional space-like manifolds of class $C^{1,0}$. When $d=n-1$, $\Sigma_\kappa^{n-1}(u)$ is contained in a countable union of $(n-1)$-dimensional time-like $C^1$-manifold. 
\end{thm}
\begin{rmk}
    Following \cite[Definition 12.11]{DGPT}, a $(d+1)$-dimensional manifold is called space-like manifold of class $C^{1,0}$ if, locally and up to a rotation of coordinates it has the graph representation
    \begin{align*}
        (x_{d+1},\cdots, x_{n-1})=g(x_1,\cdots, x_d, t),
    \end{align*}
    where $g$ and its spatial derivatives are continuous. An $(n-1)$-dimensional manifold is called time-like manifold of class $C^1$, if locally it has the graph representation 
    \begin{align*}
        t=g(x_1,\cdots, x_{n-1}),\qquad g\in C^1.
    \end{align*}
\end{rmk}
\begin{rmk}
    In the time-independent setting, our results also yield the structure of the singular set associated with the problem studied in \cite{KRS1, KRS2}. In the zero obstacle setting, we assume $A\in W^{1,p}$ with $p>n$, and in the nonzero obstacle setting $A\in C^{s}$ and $\psi\in C^{s+1}$ for $s>1$ and $s\notin \N$. For related results on structure of the singular set for the elliptic Signorini problem, we refer the reader to \cite{GP09, GPS18, JPS24}. We also refer the reader to \cite{AFS26} for the rectifiablility of free boundaries in the variable coefficients setting with $W^{1,p}$ coefficients.  
\end{rmk}
To prove Theorem \ref{thm:main}, we rely on the Weiss and Monneau monotonicity formulas. The main difficulty in our setting is the lack of optimal growth: The Carleman approach gives a growth estimate with a logarithmic loss, cf. \eqref{eq:growth_u}. As a consequence, the Weiss energy for the homogeneous scalings $u_r$ can tend to $-\infty$ as $r$ tends to zero. 
To overcome this difficulty, we establish a quantitative bound of the \emph{negative part} of the Weiss energy (see Proposition \ref{prop:epi_neg}). 
Our argument is related to the epiperimetric inequality approach developed in \cite{Shi20} for even integer frequencies and more recently in \cite[Section 7]{CCT26} for odd integer frequencies. To be more precise, at a singular point of vanishing order $\kappa$, we project the rescaled solution $u_r$ onto the eigenspaces of the Ornstein-Uhlenbeck operator, and derive evolution equations for projection coefficients. The Hermite modes of degree below $\kappa$ contribute to the negative part of the Weiss energy. The key observation is that, the Signorini conditions allow us to control the evolution of the coefficients of the negative modes by those of the neutral modes. This in turn gives a bound of the negative modes in terms of the homogeneity defect and perturbation errors.

\textbf{Notation.}  For $r>0$, we define the backward parabolic cylinder, parabolic slab, and parabolic annulus at $(0,0)\in \R^n\times \R$ by
\begin{align*}
Q_r:=B_r(0)\times (-r^2,0],\qquad
S_r:=\R^n\times (-r^2,0],\qquad 
A_r:=\R^n\times (-r^2, -(r/2)^2].
\end{align*}
We write $Q_r(x_0,t_0)=Q_r+(x_0,t_0)$ and similar definition applies to $A_r(x_0,t_0)$ and $S_r(x_0,t_0)$.
Given a set $E\subseteq \R^{n+1}$,  we write $E^+:=E\cap \{x_n>0\}$ and $E':=E\cap \{x_n=0\}$. 
We set
\begin{align*}
\rho(x,t):=|x|+|t|^{1/2},\qquad \omega(x,t):=|t|^{-1/2}\rho(x,t), \qquad Z:=x\cdot \nabla + 2t\p_t.
\end{align*}
In some sections for notation simplicity we extend the solution $u$ by even reflection about $x_n$. We denote the height function by 
\begin{align*}
H_u(r):=\frac{1}{r^2}\int_{A_{r}} u^2 G\, dxdt,\quad r>0,
\end{align*}
where $G$ is the standard backward Gaussian
\begin{align*}
G(x,t)=(-4\pi t)^{-n/2}e^{\frac{|x|^2}{4t}}\text{ for } t<0,\qquad G(x,t)=0 \text{ for } t\geq 0. 
\end{align*}
We will use $U_r(x,t):=u(rx,r^2t)/H_u(r)^{1/2}$ to denote the $L^2$-normalized scaling, and $u_r(x,t):=u(rx, r^2t)/r^\kappa$ to denote the $\kappa$-homogeneous scaling. 
Given a set $E\subseteq \R^n\times \R_-$,
\begin{align*}
L^2_G(E):=\{f:E\rightarrow \R: \|f\|_{L^2_G(E)}:=\left(\int_{E} f^2 G\, dxdt\right)^{1/2}<\infty\}.
\end{align*}
Unless otherwise specified, we use $(\cdot, \cdot)_G$ to denote the inner product in $L^2_G(A_1)$. 
We omit the integration measures $dxdt$ and $dx'dt$ when the integral domain is clear.

\section{Preliminary}\label{sec:pre}
\subsection{Zero-obstacle reduction}
In this subsection we construct a reduction to the zero obstacle problem.  A simple subtraction of the obstacle $u-\psi$ will produce an $L^\infty$-inhomogeneity, which does not need to vanish under the higher-order scalings around the singular point. Following \cite{DGPT}, we rely on the higher regularity of the obstacle to construct a reduction that ensures sufficient decay of the inhomogeneity while preserving the free boundary.

We first show a caloric extension lemma, which generalizes the constant coefficient extension lemma \cite[Lemma 4.3]{DGPT} to the variable coefficient setting.

\begin{lem}\label{lem:poly_ext}
Let $k\geq 2$ be an integer, let $s\in(k-1,k)$, and let
$q: Q'_1\rightarrow \R$ be a polynomial of parabolic degree at most $k$.
Assume that $A=(a^{ij})\in H^{s,s/2}(Q_1^+)$ with $A(0,0)=I_n$.
Then there exist an extension polynomial $\tilde q:Q_1\rightarrow \R$ of parabolic
degree at most $k$ and a constant $C$ depending on $n,s,\|A\|_{H^{s,s/2}}$ and $q$, such that
\begin{align*}
     \left|\partial_t\tilde{q}-\partial_i(a^{ij}\partial_j\tilde{q})
    \right|\leq C\rho^{s-1} \quad\text{in }Q_1^+,\qquad \tilde q=q,\quad \partial_n\tilde q=0 \quad\text{on }Q'_1.
\end{align*}
\end{lem}

\begin{proof}
Let $P^{ij}$ be the $(k-1)$-parabolic Taylor polynomial of $a^{ij}$ at $(0,0)$. The parabolic Taylor estimates for $a^{ij}$ and $\nabla_x a^{ij}$ give
\begin{equation}
    |a^{ij}-P^{ij}|\le C\rho^s,
    \qquad
    |\nabla_x a^{ij}-\nabla_x P^{ij}|\leq C\rho^{s-1}
    \qquad\text{in }Q_1^+.
    \label{eq:extension-taylor}
\end{equation}
Set
\begin{align*}
L_P:=\p_t-\p_i(P^{ij}\p_j),\qquad L_I :=\p_t-\Delta.
\end{align*}
The following observation is crucial for later construction: If $q_d$ is parabolically homogeneous of degree $d\geq 2$, then every monomial of
$(L_P-L_I)q_d =-\p_i\left((P^{ij}-\delta^{ij})\p_jq_d\right)$ has degree at least $d-1$. This is because
$P^{ij}-\delta^{ij}$ has zero constant term.

We first describe how to solve the problem for $L_I$ with a homogeneous forcing term: Let $f=f(x,t)$ be a homogeneous polynomial of degree $d-2$, $d\geq 2$, and $p=p(x',t)$ be a homogeneous polynomial of degree $d$. Then there is a homogeneous polynomial $\tilde{p}$ of degree $d$ such that
\begin{equation}
    L_I\tilde{p}=f,\qquad
    \tilde{p}|_{\{x_n=0\}}=p,\qquad
    \partial_n \tilde{p}|_{\{x_n=0\}}=0
    \label{eq:extension-homogeneous}
\end{equation}
Indeed, we expand $f$ in powers of $x_n$ as
\begin{align*}
    f(x,t)=\sum_{j=0}^{d-2}\frac{x_n^j}{j!}f_j(x',t).
\end{align*}
It is not hard to check that the polynomial
\begin{align*}
\tilde{p}(x,t)=\sum_{j=0}^{d}\frac{x_n^j}{j!}\tilde{p}_j(x',t)
\end{align*}
with
\begin{align*}
\tilde{p}_0=p,\quad \tilde{p}_1=0,\quad 
    \tilde{p}_{j+2}
    :=(\p_t-\Delta')\tilde{p}_j- f_j,
    \qquad 0\leq j\leq d-2
\end{align*}
is the desired extension. 

For given $q$ on $Q'_1$, we will now find a polynomial extension $\tilde{q}$ which satisfies the desired property.  
To this end, we decompose $q$ and $\tilde{q}$ into their homogeneous components $q(x',t)=\sum_{d=0}^k q_d(x',t)$ and $\tilde{q}(x,t)=\sum_{d=0}^k \tilde{q}_d(x,t)$, where $q_d, \tilde{q}_d$ are homogeneous polynomials of parabolic degree $d$. We will construct $\tilde{q}_d$ inductively, such that $\tilde{q}$ satisfies the boundary conditions and $L_P\tilde{q}$ has parabolic degree at least $k-1$.  
We start with $\tilde{q}_0:=q_0$ and $\tilde{q}_1:=q_1$.
For $2\leq d\leq k$, suppose $\tilde{q}_0,\ldots,\tilde{q}_{d-1}$ have been chosen. Let $F_{d-2}$ denote the $(d-2)$-homogeneous component of
\begin{align*}
    L_P\left(\sum_{\ell=0}^{d-1}\tilde{q}_\ell\right).
\end{align*}
We apply \eqref{eq:extension-homogeneous} with $p=q_d$ and
$f=-F_{d-2}$ to obtain a homogeneous polynomial $\tilde{q}_d$ with $\tilde{q}_d=q_d$, $\p_n\tilde{q}_d=0$ on $Q'_1$, and $L_I\tilde{q}_d=-F_{d-2}$. Since all homogeneous components of $(L_P-L_I)\tilde{q}_d$ have degree at least $d-1$ from our previous observation, we conclude that the $(d-2)$-component of
$L_P\tilde{q}_d=L_I\tilde{q}_d + (L_P-L_I)\tilde{q}_d$ is also $-F_{d-2}$, and all its other terms
have degree at least $d-1$. This shows that $L_P\left(\sum_{\ell=0}^{d}\tilde{q}_\ell\right)$ has degree at least $d-1$.
After step $d=k$, we obtain an extension $\tilde{q}$ with 
\begin{align}\label{eq:LPq}
|L_P\tilde q(x,t)|\le C\rho(x,t)^{k-1}\text{ in }Q_1^+,\qquad \tilde{q}=q,\quad \p_n\tilde{q}=0 \text{ on }Q'_1.
\end{align}
To see that $\tilde{q}$ satisfies the desired differential inequality, we note that by \eqref{eq:LPq}, \eqref{eq:extension-taylor}, and the assumption $s\leq k$, 
\begin{align*}
    \left|\partial_t\tilde q -\partial_i(a^{ij}\partial_j\tilde q)\right|
    &\leq |L_P\tilde q|
       +\left|(a^{ij}-P^{ij})\partial_{ij}\tilde q\right|
       +\left|\partial_i(a^{ij}-P^{ij})\partial_j\tilde q\right|\\
    &\leq C\bigl(\rho^{k-1}+\rho^s+\rho^{s-1}\bigr)
     \leq C\rho^{s-1},
\end{align*}
where $C$ depends on $a^{ij}$ and $q$. This completes the proof.
\end{proof}

In the next proposition, we construct a reduction to zero obstacle which is suitable for analyzing the solution around  singular free boundary point. 
\begin{prop}[Reduction to the zero obstacle]\label{prop:reduction}
Let $u$ be a solution to the parabolic Signorini problem \eqref{eq:Signorini_main}--\eqref{eq:Signorini_bdry}. 
Assume the coefficient matrix $A$ and the obstacle $\psi$ satisfy    \eqref{ass:nonzero_obstacle}. Let $k:=\lceil s\rceil$. Let $q$ be the parabolic Taylor polynomial of degree $k$ of $\psi$ at $(0,0)$, and let $\tilde{q}$ be the polynomial extension of $q$ in Lemma \ref{lem:poly_ext}. Let
\begin{align*}
v:=u-\tilde{q}-(\psi-q).
\end{align*}
Then $v$ solves the Signorini problem with zero obstacle:
\begin{alignat}{2}
\p_t v - \p_i(a^{ij}\p_j v)&= f\quad &\text{ in } Q_1^+,\label{eq:Signorini_main_2}\\
v\geq 0,\quad -\p_n v \geq 0, \quad v \p_n v&=0 &\text{ on } Q'_1, \label{eq:Signorini_bdry_2}
\end{alignat}
where $f$ satisfies
\begin{align*}
|f(x,t)|\leq C \rho(x,t)^{s-1} \qquad \text{ in } Q_1^+.
\end{align*}
Here $C$ depends on $\|A\|_{H^{s,s/2}}$, $n, s$ and $\|\psi\|_{H^{s+1,(s+1)/2}}$. Furthermore, $\Gamma_u=\Gamma_v$. 
\end{prop}
\begin{proof}
Let $L:=\p_t-\p_i(a^{ij}\p_j)$. Then
\begin{align*}
Lv = -L \tilde{q}-L(\psi-q)=:f.
\end{align*}
From the regularity of $\psi$ and Taylor estimates, the reminder $R:=\psi-q $ satisfies
\begin{align*}
\rho ^{-2} |R|+ \rho^{-1} |\nabla R| + |\p_t R|+ |\p_{ij} R|\leq C\rho^{s-1}.
\end{align*}
This together with the boundedness of $A$ and $|\nabla A|$ implies $|L R|\leq C\rho^{s-1}$. Together with Lemma \ref{lem:poly_ext} we get
\begin{align*}
|f|\leq |L\tilde{q}|+|L R|\leq C\rho^{s-1}.
\end{align*} 
Note that $v=u-\psi$ and $\p_n v=\p_n u$ on $Q'_1$ by our construction. Thus $v$ satisfies the Signorini condition with zero obstacle and $\Gamma_v=\Gamma_u$. 
\end{proof}

\subsection{Global solutions, vanishing order and compactness}\label{sec:global}
Our techniques require us to work with solutions defined on the whole time slab $\R^n_+\times (a,b)$. Thus we further extend the reduced solution $u$ to \eqref{eq:Signorini_main_2}--\eqref{eq:Signorini_bdry_2}  by a spatial cut-off $\zeta$ with $\supp\zeta\subseteq B_{2/3}$ and $\zeta=1$ in $B_{1/2}$ as in \cite[Section 2.2]{AS25}. This leads to the new inhomogeneity 
\begin{align*}
\tilde{f}=f\zeta -\p_i(a^{ij}u\p_j\zeta)-\p_i\zeta a^{ij}\p_j u.
\end{align*}
Note that the first term has the bound $C\rho^{s-1}$ and the rest terms are supported in $B_{2/3}\setminus B_{1/2}$. This motivates us to consider the following class of global solutions:

\begin{defi}[Global solutions]\label{defi:global_sol}
Let $A$ be a symmetric coefficient matrix satisfying \eqref{eq:unif}--\eqref{eq:off_diagonal} with $A-I_n\in W^{1,1}_p(S_1)$, $p>n+2$,  and $A=I_n$ outside $Q_1$. Let $f$ be an inhomogeneity with the decomposition $f=f_0+f_c$, where for some constant $F>0$ and $s\in (1,\infty)$
\begin{alignat*}{2}
|f_0|\leq F \rho^{s-1},\quad \supp(f_0)\subset Q_1,\qquad f_c \in L^p(S_1),\quad \supp(f_c)\subset \{1/2 \leq |x| \leq 1\}.
\end{alignat*}
For $s=\infty$ we assume $f_0=0$. Assume $f_0, f_c$ are even in $x_n$, and $A(x',-x_n,t)=JA(x',x_n,t)J$, where $J=\text{diag}(1,\cdots, 1,-1)$.  \\
 We say $u\in \mathcal{G} ^{A,f}(S_1)$, if $u\in W^{2,1}_2(S_1^\pm)\cap L^\infty(S_1)$, $\nabla u \in H^{\alpha,\frac{\alpha}{2}}(S_1^\pm\cup S'_1)$ for some $\alpha\in (0,1)$, $u$ is even in $x_n$, $\supp (u)\subset Q_1$, and $u$ satisfies
\begin{alignat*}{2}
\p_t u - \p_i(a^{ij}\p_j u)&= f\quad &\text{ in } S_1^\pm,\\
u\geq 0,\quad -\p_n u \geq 0, \quad u \p_n u&=0 &\text{ on } S'_1.
\end{alignat*}
\end{defi}
We recall the following weighted Gaussian energy estimate for global solutions, which is crucial for the Carleman approach in \cite{AS25}. 

\begin{prop}[Weighted Gaussian estimates]\label{prop:H2est}
Let $u\in \mathcal{G}^{A,f}(S_1)$. Set $\omega := 1+ |x|/\sqrt{|t|}$. Then for every  $\ell\in [0,2]$, there is $C=C(n,p,\|A-I_n\|_{W^{1,1}_p},\lambda, \Lambda)>0$ such that for $0<r<1/4$, we have
\begin{align*}
\esssup_{t\in (-r^2,0)}\int_{\R^n} \omega^\ell |t|^2 |\nabla u|^2 G\, dx+ \int_{S_r^\pm}\omega^\ell \left(u^2+|t|\nabla u|^2 + |t|^2|D^2 u|^2 + |t|^2|\p_tu|^2\right) G &\\
\leq C\int_{S_{2r}^\pm} \omega^\ell \left(u^2+ |t|^2 f^2\right)G.
\end{align*}
\end{prop}
\begin{proof}
After a translation and rescaling, the smallness assumptions of \cite[Lemma A.8]{AS25}  are satisfied by the regularity of $A$. Thus the assertion follows directly from \cite[Lemma A.8]{AS25} and equation (A.31) in \cite{AS25}.
\end{proof}

Since the backward parabolic cylinders contain no information of a solution in future time, the topological free boundary $\Gamma_u$ may not be preserved when restricting solutions to sub-cylinders. Thus, similar as \cite{DGPT}, we will work with the extended free boundary 
\begin{align}\label{eq:fb}
	\Gamma_u^\ast &:=\{(x',0,t)\in S'_1: u(x',0,t)=0,\quad \p_n u(x',0,t)=0\}.
\end{align}
It is easy to see that $\Gamma_u\subset \Gamma_u^\ast$. The inclusion can be proper, cf.  \cite[Remark 10.9]{DGPT}.

Our solution class imposes an additional decay on the inhomogeneities compared with \cite{AS25}: Let $f$ be the inhomogeneity in Definition \ref{defi:global_sol}, then for every $\ell\geq 0$ and $N>0$,
\begin{equation}\label{eq:growth_f}
\begin{split}
 \int_{S_r}\omega^\ell |t|^2 f^2G &\leq C_{n,s,\ell} F^2r^{2s+4}+C_{n,p,\ell, N}r^{N}\|f_c\|_{L^p}^2.
 \end{split}
\end{equation}
Indeed, using $x=\sqrt{|t|}y$ we have
\begin{align*}
\int_{S_r} \omega^\ell |t|^2 f_0^2 G\leq C_{n,s}F^2 r^{2s+4}\int_{\R^n} (1+|y|)^{\ell+2s-2} e^{-\frac{|y|^2}{4}}\, dy.
\end{align*}
The estimate of $f_c$ follows from the H\"older inequality and the support assumption on $f_c$.  This additional decay allows us to obtain asymptotic information around free boundary points with higher vanishing order, which we explain in the remark below.

\begin{rmk}[Vanishing order, growth estimates and doubling estimates]
\label{rmk:generalization}
Let $u\in \mathcal{G}^{A,f}(S_1)$. Recall the vanishing order at $(0,0)\in \Gamma_u^\ast$ from \cite[Definition 4.1]{AS25}:
\begin{align*}
\kappa:=\limsup_{r\rightarrow 0+}\frac{ \ln H_u(r)^{1/2}}{\ln r},\qquad \log 0:=-\infty.
\end{align*}
With \eqref{eq:growth_f} at hand, if 
$\kappa<\bar \kappa<1+s$, the results in \cite[Section 4]{AS25} hold at $(0,0)$, 
More precisely, if $\kappa<\bar \kappa<1+s$, then the limsup is a limit in the definition of the vanishing order. 
The arguments of \cite[Lemma 4.7]{AS25}, with the forcing estimate \eqref{eq:growth_f}, give that 
\begin{align}
H_u(r)&\leq C r^{2\kappa}\left(1+|\ln r|^4\right), \qquad \forall  0<r<r_0,\label{eq:growth_u}
\end{align}
where $C=\tilde{C} \left(\|u\|^2_{L^2(S_1)}+F^2 +\|f_c\|_{L^p(S_1)}^2\right)$ with $\tilde{C}$ and $r_0$ depending on $n,p,\lambda, \Lambda, \|A-I_n\|_{W^{1,1}_p}, \bar\kappa$ and $s$.
The following rough nondegeneracy estimate follows directly from the definition of the vanishing order: for sufficiently small $\epsilon>0$, there are positive constant $c_{\epsilon, u}$ and radius $r_{\epsilon, u}$ such that
\begin{align}
H_u(r)&\geq c_{\epsilon, u}r^{2\kappa+\epsilon},\qquad \forall  0<r<r_{\epsilon, u}.\label{eq:nondeg_u}
\end{align}
The doubling estimate \cite[Lemma 4.8]{AS25} holds and yields for any small $\epsilon>0$, 
\begin{align}
H_u(Rr)&\leq C R^{2\kappa+2\epsilon} H_u(r),\qquad \forall R>8,\quad 0<Rr<r_{\epsilon, u}. \label{eq:doubling}
\end{align}
We remark that \eqref{eq:doubling} follows from the Carleman estimate, rather than from dividing the upper and lower growth bounds in \eqref{eq:growth_u} and \eqref{eq:nondeg_u}. The constant $C$ in \eqref{eq:doubling} depends on $n,p,\lambda, \Lambda, \bar\kappa, \|A-I_n\|_{W^{1,1}_p},\|u\|_{L^2(S_1)}, F, \|f_c\|_{L^2(S_1)}$, particularly it is independent of $\epsilon$, $r$ and $R$.  

Throughout, we suppress the dependence of the constants and radii on $n,p,\lambda, \Lambda, \bar \kappa, A, F, f_c$ and $\|u\|_{L^2(S_1)}^2$. 
\end{rmk}

Remark \ref{rmk:generalization} guarantees the following compactness result:

\begin{prop}[Compactness]\label{prop:compactness}
Assume $(0,0)\in \Gamma_u^\ast$ has vanishing order $\kappa < s+1$. Let $U_{r}(x,t):=u(rx,r^2t)/H_u(r)^{1/2}$.
    	Then for any $r_j\rightarrow 0$, there exists a subsequence (not relabeled)  and $U_0:\R^n\times (-\infty, 0]\rightarrow \R$, such that 
    	\begin{align*}
    	\int_{S_R^\pm}\left(|U_{r_j}-U_0|^2 + |t||\nabla U_{r_j}-\nabla U_0|^2\right) G &\rightarrow 0 \text{ as } j\rightarrow \infty, 
    	\end{align*}
    	and for each $R>1$, $0<\delta<1$,
    	\begin{align*}
    	\nabla^2 U_{r_j}\rightharpoonup \nabla ^2 U_0, \quad \p_t U_{r_j}&\rightharpoonup \p_t U_0 \quad \text{ weakly in }  L^2_G(S_R^\pm\setminus S_\delta^\pm),\\
    	\nabla U_{r_j}&\rightharpoonup \nabla U_0\quad \text{ weakly in } L^2_G(S'_R\setminus S'_\delta).
    	\end{align*}
    	The blow-up limit $U_0$ is a nontrivial global solution to the Signorini problem for the heat operator on $\R^n\times \R_-$.
    	Furthermore, $U_0$ has vanishing order $\kappa$  at $(0,0)$, and satisfies the growth estimates: for all $R>8$, 
    	\begin{align}
    	\frac{1}{R^2}\int_{S_R^\pm}\left( U_0^2 + |t||\nabla U_0|^2 + |t|^2 |\nabla^2 U_0|^2 + |t|^2 |\p_t U_0|^2 \right) G\, dxdt &\leq \frac{C}{R^2} \int_{S_{2R}^\pm}U_0^2 G\, dxdt\leq CR^{2\kappa},\label{eq:H2}\\
  \sup_{Q_R}\left(|U_0|+ R|\nabla U_0|\right)&\leq C R^\kappa.\label{eq:bound_JP}
    	\end{align}
\end{prop}
\begin{proof}
The compactness and preservation of vanishing order follow from the proof of \cite[Proposition 4.9]{AS25}, using the growth and doubling estimates in Remark \ref{rmk:generalization}. The normalized inhomogeneity converges to zero because of \eqref{eq:growth_f}, \eqref{eq:nondeg_u} and that $\kappa<s+1$. It remains to establish \eqref{eq:H2} and \eqref{eq:bound_JP}.

The first inequality in \eqref{eq:H2} follows from applying Proposition \ref{prop:H2est} to $U_{r_j}$ as well as the compactness results.  To show the second inequality in \eqref{eq:H2}, we note that by \eqref{eq:doubling}, for any $\epsilon>0$, there exist $r_{\epsilon,u}>0$ and a constant $C$ independent of $\epsilon, r,R$ such that
\begin{align*}
	H_{U_r}(R)=\frac{H_u(Rr)}{H_u(r)}\leq CR^{2\kappa+2\epsilon},  \qquad R>8, \quad Rr<r_{\epsilon,u}.
\end{align*}
Now fix an arbitrary $R>8$ and $\epsilon>0$. Along the converging subsequence we have $Rr_j<r_{\epsilon,u}$ for all sufficiently large $j$. Thus the strong $L^2_G$ convergence on the fixed annulus gives 
\begin{align*}
	H_{U_0}(R)\leq CR^{2\kappa+2\epsilon}.
\end{align*}
Now we let $\epsilon\rightarrow 0$ while keeping $R$ fixed. Since $C$ is independent of $\epsilon$, we thus obtain
\begin{align*}
H_{U_0}(R)\leq CR^{2\kappa}.
\end{align*}
This together with an $L^\infty-L^2$ estimate, cf. \cite[Lemma A.4, A.5]{AS25}, yields that 
\begin{align*}
	\sup_{Q_R}|U_0|\leq CR^{\kappa},\qquad \forall R>8. 
\end{align*}
  Using \cite[Theorem 4.3]{JP24} and the scaling $v(x,t)=U_0(Rx,R^2t)$ we find \eqref{eq:bound_JP}.
\end{proof}

\subsection{Weiss and Monneau energy functional}
Consider the energy space
\begin{align*}
\mathcal{E}_G(S_1):=\{u: u, \sqrt{|t|}\nabla u\in L^2_G(S_1)\}.
\end{align*}
 Let $\kappa>0$. For $u\in \mathcal{E}_G$ and a comparison function $q\in \mathcal{E}_G$,  define the  Weiss and Monneau energy functional: 
\begin{align*}
W_\kappa(r,u)=\frac{1}{r^{2\kappa+2}}\int_{A_{r}}\left(|t||\nabla u|^2-\frac{\kappa}{2}u^2\right) G,\qquad 
M_\kappa(r,u,q)=\frac{1}{r^{2\kappa+2}}\int_{A_{r}}(u-q)^2 G.
\end{align*}
The next proposition builds a connection between the Weiss and Monneau functional.
\begin{prop}\label{prop:5.1}
Let $w\in \mathcal{E}_G(S_1)\cap W^{2,1}_2(S_1^\pm)$, even in $x_n$,  be a solution to 
\begin{align*}
\p_t w-\Delta w=g \text{ in } S_1^\pm,\qquad w\p_n w=0 \text{ on } S'_1,
\end{align*}
where $g\in L^2(S_1)$. For an even $\kappa$-homogeneous caloric polynomial $q$, the following identities hold for almost every $r\in (0,1)$:
\begin{align*}
W_\kappa(r,w)&=\frac{1}{2r^{2\kappa+2}}\int_{A_{r}}w(Zw-\kappa w)G  -\frac{1}{r^{2\kappa+2}}\int_{A_{r}} twgG,\\
\frac{d}{dr}W_\kappa(r,w)&\geq \frac{1}{r^{2\kappa+3}}\int_{A_{r}}\left((Zw-\kappa w)^2  - 2t g(Zw-\kappa w)\right)G,\\
\frac{d}{dr}M_\kappa(r,w, q)&=\frac{4}{r}W_\kappa(r,w) - \frac{4}{r^{2\kappa + 3}}\int_{A_{r}}t(w-q)g G +\frac{8}{r^{2\kappa+3}}\int_{A'_{r}}t q\p_n wG.
\end{align*}
\end{prop}
\begin{proof}
The proof follows from a direct computation using the bilinear identity below. We refer to \cite[Proposition 5.1]{AS25} for the first identity, \cite[Theorem 13.1]{DGPT} for the second one,  and the computation in \cite[p.82]{DGPT} for the last identity.
\end{proof}
\begin{lem}[Bilinear identity] \label{lem:Z}
Let $w_i$, $i=1,2$ be solutions to $\p_tw_i-\Delta w_i=g_i$ in $A_{r}^\pm$. Assume $w_i$ are even in $x_n$. Then
\begin{align*}
\int_{A_{r}} w_1 Z w_2 G &= \int_{A_{r}} w_2Zw_1 G  + \int_{A_{r}} 2t (w_1g_2-w_2g_1)G + \int_{A'_{r}} 4t(-w_1 \p_n w_2 + w_2\p_n w_1) G.
\end{align*}
\end{lem}
\begin{proof}
Using the equation of $w_i$, integration by parts and $2t \nabla G= Gx$ we obtain
\begin{align*}
\int_{A_{r}} w_i Zw_j G=\int_{A_{r}} \left(-\nabla w_i\cdot \nabla w_j + w_i g_j \right) 2t G - \int_{A'_{r}} 4tw_i \p_{n}w_j G.
\end{align*}
This leads to the desired identity.
\end{proof}

For the remainder of the paper we fix $\kappa=2m<s+1$, $m\in N_+$, and let 
\begin{align}\label{eq:parameter}
\gamma=1-\frac{n+2}{p},\qquad \eta = s+1-\kappa>0, \qquad 0<\sigma<\min\{\gamma, \eta\},
\end{align}
where $\eta=\infty$ in the case $s=\infty$. 

We will apply Proposition \ref{prop:5.1} to the homogeneous scalings 
\begin{align*}
u_r(x,t):=r^{-\kappa} u(rx,r^2t),\quad f_r(x,t):=r^{-\kappa+2}f(rx,r^2t),\quad A_r(x,t):=A(rx,r^2t).
\end{align*}
Then $u_r$ solves $\p_t v-\Delta v=g_r$ in $S_{1/r}^\pm$ with 
\begin{align*}
g_r:= (A_r-I_n):D^2u_r+ (\nabla\cdot A_r)\cdot \nabla u_r+ f_r.
\end{align*}
In what follows, $C_\sigma$ denotes a positive constant depending on $n,p,\lambda, \Lambda, \kappa, s, \sigma, \|A\|_{W^{1,1}_p}, \|u\|_{L^2(S_1)}, F$ and $\|f_c\|_{L^p}$, which may vary from line to line. When $s=\infty$, the dependence on $s$ and $F$ is omitted.  

\begin{prop}\label{prop:diff_WM}
Let $u\in \mathcal{G}^{A,f}(S_1)$ with  $\kappa<1+s$. Let $q$ be an even $\kappa$-homogeneous caloric polynomial satisfying $q\geq 0$ on $S'_1$.  Then for almost every $r \in (0,1/2)$,
\begin{align}
\frac{d}{dr}W_{\kappa}(r,u)&\geq \frac{1}{2r^{2\kappa+3}}\int_{A_{r}} (Zu-\kappa u)^2G - C_\sigma r^{2\sigma-1},\label{eq:dW}\\
r\frac{d}{dr}M_\kappa(r,u,q)&\geq 4W_\kappa(r,u) - C_{q,\sigma} r^{\sigma}.\label{eq:dM}
\end{align}
\end{prop}
\begin{proof}
We apply Proposition \ref{prop:5.1}  to the $\kappa$-homogeneous scaling $u_r$. It suffices to show
\begin{align}\label{eq:g_r}
\|tg_r\|_{L^2_G(A_{1})} \leq C \left(r^\gamma |\ln r|^2 + F r^\eta\right), \qquad \forall r\in (0,1/2).
\end{align}
The estimate \eqref{eq:dW} follows from \eqref{eq:g_r} and Young's inequality. We will estimate the three terms in  $g_r$ separately.  The $f_r$ term can be directly estimated using \eqref{eq:growth_f} and $\eta = s+1-\kappa$. We explain below the estimates of gradient and Hessian terms.

\noindent \emph{Estimate of $(\nabla\cdot A_r)\cdot \nabla u_r$:} By H\"older inequality and that $|t|\leq  1$ in $A_1$, for $q:=\frac{2p}{p-2}$, 
\begin{align*}
\|t(\nabla \cdot A_r)\cdot \nabla u_r\|_{L^2_G(A_1)}\leq  \|\nabla\cdot A_r\|_{L^p(A_1)}\|\nabla u_r\sqrt{G}\|_{L^q(A_1)}.
\end{align*}
It follows from the scaling and $A\in W^{1,1}_p$ with $p>n+2$ that
\begin{align}\label{eq:Ar}
\|\nabla\cdot A_r\|_{L^p(A_1)}\leq r^\gamma\|\nabla A\|_{L^p(S_1)} \leq C r^\gamma.
\end{align}
Let $v_r:=\nabla u_r\sqrt{G}$. By Proposition \ref{prop:H2est} and \cite[Claim A.1]{DGPT},
\begin{align*}
\|v_r\|^2_{L^\infty_tL^2_x(A_1)} + \|\nabla v_r\|_{L^2(A_1)}^2 \leq C\int_{S_2^+} \left(u_r^2 + |t|^2 f_r^2\right)G.
\end{align*}
By interpolation and spatial Gagliardo-Nirenberg inequality for almost every $t\in (-1,-1/4)$
\begin{align*}
\|v_r(t)\|_{L^q}\leq C \|\nabla v_r(t)\|_{L^2}^{\theta}\|v_r(t)\|_{L^2}^{1-\theta},\qquad \theta=\frac{n}{p},
\end{align*} 
and then H\"older inequality in time, we get
\begin{align*}
\|v_r\|_{L^q(A_1)}&\leq C\|v_r\|_{L^\infty_tL^2_x(A_1)}^{1-\frac{n}{p}}\|\nabla v_r\|_{L^2(A_1)}^{\frac{n}{p}}\leq C \int_{S_2^+} \left(u_r^2 + |t|^2 f_r^2\right)G.
\end{align*} 
Therefore, using \eqref{eq:growth_u}, \eqref{eq:growth_f} and \eqref{eq:Ar}, we obtain
\begin{align*}
\|t(\nabla\cdot A_r)\cdot \nabla u_r\|_{L^2_G(A_1)}\leq C r^\gamma\left(|\ln r|^2 + Fr^\eta + C_{N,p} r^N\right). 
\end{align*}

\noindent\emph{Estimate of $(A_r-I_n):D^2 u_r$:} The bound $|A_r-I_n|\leq Cr^\gamma \omega^\gamma$, the weighted Gaussian estimate in Proposition \ref{prop:H2est}, and \eqref{eq:growth_u} give the same upper bound for $\|t(A_r-I_n):D^2 u_r\|_{L^2_G(A_1)}$.

To get \eqref{eq:dM}, we first observe that using $q\geq 0$ and $\p_n u_r\leq 0$ on $S'_1$ , 
\begin{align*}
\frac{d}{dr}M_\kappa(r,u,q)\geq \frac{4}{r}W_\kappa(r,u)- \frac{4}{r^{2\kappa+3}}\int_{A_r}t(u-q)gG.
\end{align*}
By Cauchy-Schwarz inequality and scaling,
\begin{align*}
\frac{1}{r^{2\kappa+3}}\int_{A_r}|t(u-q)g|G\leq \frac{1}{r}\|tg_r\|_{L^2_G(A_1)}\|u_r-q_r\|_{L^2_G(A_1)}.
\end{align*}
Then by \eqref{eq:g_r}, \eqref{eq:growth_u}, as well as $q_r=q$, we obtain \eqref{eq:dM}.
\end{proof}

\section{Characterization of the singular set}\label{sec:char_sing}
In this section, we characterize the singular free boundary  point, at which the contact set has zero backward density with respect to the $\mathcal H^n$ measure in the thin space, cf. \eqref{eq:density}. We note that if $(x_0,t_0)\in \Gamma_u^\ast$ and satisfies \eqref{eq:density}, then $(x_0,t_0)\in \Gamma_u$, because an interior point of the contact set has density one.
\begin{prop}[Characterization of singular points]\label{prop:Charc}
Assume $u\in \mathcal{G}^{A,f}(S_1)$. Assume $(0,0)\in \Gamma_u^\ast$ with vanishing order $\kappa$ with $\kappa<s+1$. Let $U_r$ be the rescalings defined in Proposition \ref{prop:compactness}. 
    	Then the following statements are equivalent:
    	\begin{itemize}
    		\item[(i)] $(0,0)$ is a singular point.
    		\item[(ii)] Every blow-up of $u$ is a nonzero caloric $\kappa$-homogeneous polynomial $p_\kappa$ in $S_\infty$ with
    		$$ \Delta p_\kappa -\partial_t p_\kappa=0, \quad p_\kappa (x',0,t) \ge 0, \quad p_\kappa(x',-x_n,t)=p_\kappa(x',x_n,t).$$
    		\item[(iii)] $\kappa =2m$ for some $m\in \N_+$.
    	\end{itemize}
\end{prop}
\begin{proof}
We follow the proof of \cite[Proposition 12.2]{DGPT}. The main difference lies in (iii)$\implies$(ii): The Carleman approach gives the preservation of the vanishing order in the blow-up limit, however, it does not directly imply that blow-ups are homogeneous. We will use a shrinkdown argument to establish this.

(i)$\implies$(ii):  We extend $U_r$ evenly about $x_n$. Then $U_r$ solves 
\begin{align*}
\p_t U_r -\p_i(a^{ij}_r \p_jU_r)=f_r - 2a^{nn}_r\p_n^+ U_r\mathcal{H}^n\lfloor_{\Lambda_{U_r}} \text{ in } S_{1/r}, \quad f_r:=\frac{r^2 f(rx, r^2t)}{H_u(r)^{1/2}}
\end{align*} 
in the sense of distribution, with the usual even reflection of the coefficients. By \eqref{eq:growth_f} and \eqref{eq:nondeg_u}, $f_r\rightarrow 0$.  Furthermore, since $(0,0)$ is a singular point, by scaling we have $\lim_{r\rightarrow 0}\mathcal{H}^n(\Lambda_{U_r}\cap Q'_1)=0$. By Proposition \ref{prop:compactness}, there is a sequence  $r_j\rightarrow 0$ such that 
\begin{align*}
\int_{\Lambda_{U_{r_j}}\cap K'} a^{nn}_{r_j}\p_nU_{r_j}\phi\leq C\|\phi\|_{L^\infty(K')} \|\p_n U_{r_j}\|_{L^2(K')}\mathcal{H}^{n}(\Lambda_{u_{r_j}}\cap K')^{1/2}\rightarrow 0,
\end{align*} 
for any compact $K'$ away from $t=0$. Thus the blow-up limit $U_0$ of $U_{r_j}$ is a nontrivial global solution to the heat equation
  \begin{align*}
  	\p_t v-\Delta v=0 &\text{ in } \R^n\times (-\infty,0), \quad v(x',0,t) \geq 0,\quad v(x',x_n,t)=v(x',-x_n,t)
  \end{align*}
with $\sup_{B_R \times [-R^2,0]}|U_0|\leq CR^\kappa$ for all $R>8$. By the classification of the ancient solutions to the heat equation, cf. eg. \cite{CM21}, $U_0=\sum_{|\alpha|\leq \kappa}c_\alpha p_\alpha$, where $p_\alpha$ with multi-index $\alpha\in \N^n$ are caloric polynomials with degree $|\alpha|$. We further infer from the vanishing order of $U_0$ at $(0,0)$ is $\kappa$ that, $\kappa$ is an integer and $c_\alpha=0$ for $|\alpha|<\kappa$. 
\\
(ii)$\implies$ (iii): This follows exactly as in \cite{DGPT}.\\
(iii)$\implies$ (ii): 
Let $U_0$ be a blow-up limit at $(0,0)$ with $\kappa=2m$ obtained in Proposition \ref{prop:compactness}. In particular, $U_0$ is a global solution to Signorini problem corresponding to the heat equation with vanishing order $2m$ at $(0,0)$. By \cite[Theorem 12.6]{DGPT}, we have the following asymptotic expansion:
\begin{align}\label{eq:approx}
	U_0 (x,t) = p_\kappa (x,t) + o(\rho(x,t)^\kappa),\quad \kappa=2m
\end{align}
and  $p_\kappa$ is a non-zero caloric polynomial of degree $\kappa$. To show that $U_0$ is homogeneous, it suffices to consider the shrink-down
\begin{align*}
U_{0,R}(x,t):=\frac{U_0(Rx,R^2t)}{R^\kappa} 
\end{align*}
and show that along a sequence $R_j\rightarrow \infty$, the shrink-down limit is $\kappa$-homogeneous.

Indeed, using the second equality in \eqref{eq:H2} we have, for $\delta>0$ small and for $R>8\delta^{-1}$, 
\begin{align*}
	\int_{S_{\delta }} U_{0, R}^2 G \le  C \delta ^{2+2 \kappa}.
\end{align*}
By an energy estimate, cf. \cite[Lemma 5.3]{DGPT}, for any $R_1$, $R_2$ large, 
\begin{align*}
	\int_{S_{\rho}} |t||\nabla (U_{0,R_1}- U_{0,R_2})|^2G   &\leq C \int_{S_{2\rho}} | U_{0,R_1}- U_{0,R_2}|^2G,\quad \rho\in (0,1).
\end{align*}
At this stage, we can proceed like the proof of Proposition 4.9 in \cite{AS25}, which relies on the uniform a priori $W^{2,1}_2$ bound of $U_{0,R}$, cf. \eqref{eq:H2}, to conclude that there is a global solution $U_{0,\infty}$ to the Signorini problem for the heat operator, such that along a sequence $R_j\rightarrow \infty$, 
\begin{align}\label{eq:H2_uR}
\lim_{j\rightarrow \infty}\int_{S_{R}}\left(|U_{0,R_j}-U_{0,\infty}|^2 + |t||\nabla U_{0,R_j}-\nabla U_{0,\infty}|^2\right)G=0,\quad \forall R>0.
\end{align}
Now, fix an arbitrary $r>0$. By the scaling properties of Weiss energy, we have
\begin{align*}
 W_\kappa(U_{0,R_j},r)=W_\kappa(U_{0}, rR_j),\quad \forall j.
\end{align*}
Since $r\mapsto W_\kappa(U_0,r)$ is monotonically increasing  by \cite[Theorem 13.1]{DGPT},  and $W_\kappa(U_0, rR_j)$ is uniformly bounded by \eqref{eq:H2}, taking $j\rightarrow \infty$ in the above equation and using \eqref{eq:H2_uR} to pass to the limit in the left hand side, we obtain
\begin{align*}
W_\kappa(U_{0,\infty},r)=W_\kappa(U_0,\infty).
\end{align*}
This shows that the Weiss energy of $U_{0,\infty}$ is constant. Since $U_{0,\infty}$ is a global solution to the Signorini problem, constant Weiss energy implies that $U_{0,\infty}$ is $\kappa$-homogeneous and $W_\kappa(U_{0,\infty},r)\equiv 0$. 
This together with the monotonicity of $W_\kappa(U_0,r)$ and \eqref{eq:approx} gives
$W_\kappa(U_0,0+)=W_\kappa(U_0,\infty)=0$. Therefore, $U_0$ is homogeneous of degree $\kappa$ and consequently $U_0=p_\kappa$ by \eqref{eq:approx}.\\
(ii)$\implies$(i): Assume $(0,0)$ is not a singular point. Then there exist $\delta>0$ and $r_j \to 0$ such that
\begin{align}\label{eq:contr11}
\mathcal H^n (\Lambda_{U_{r_j}} \cap Q_1') \geq \delta.
\end{align} 
 Fix $\epsilon\in (0,\delta/20)$. By Proposition \ref{prop:compactness} and the trace theorem, along a subsequence (not relabelled), $U_{r_j} \to U_0$ in $L^2 (K'_\epsilon)$, $K'_\epsilon:=B_1' \times (-1,-\epsilon)$, for some nonzero $U_0$, and a.e. in $K'_\epsilon$. The almost everywhere convergence yields
 \begin{align*}
\limsup_{j\rightarrow \infty} \chi_{\Lambda_{U_{r_j}}} \leq \chi_{\Lambda_{U_0}} \quad \text{ a.e. in } K'_\epsilon,
\end{align*}
which by reverse Fatou theorem gives
\begin{align*}
\mathcal{H}^n(\Lambda_{U_0}\cap K'_\epsilon)\geq \limsup_{j\rightarrow \infty} \mathcal{H}^n(\Lambda_{U_{r_j}}\cap K'_\epsilon)\geq \delta -C_n\epsilon>\delta/2.
\end{align*}
Since $U_0$ is a nonzero caloric homogeneous polynomial by (ii), the above inequality implies $U_0$ must vanish identically on $S_\infty'$. Holmgren's uniqueness theorem then implies that $U_0$ vanishes identically in $S_\infty$, contradicting the fact that $U_0$ is nonzero.
\end{proof}

\section{Weiss energy and Monneau-type monotonicity formula}\label{sec:Weiss_Monneau}
\subsection{Hermite modes and projections}
Fix $\kappa=2m<1+s$, $m\in \N_+$. Let $d\mu:=(2\pi)^{-n/2}e^{-|y|^2/2}dy$ on $\R^n$. Let $\{H_\alpha\}_{\alpha\in \mathcal{I}}$ be the family of multidimensional Hermite polynomials that are even in $y_n$ and normalized to have norm one in $L^2_\mu(\R^n)$. By the imposed symmetry and the linear independence of the Hermite polynomials, the index set is characterized by $\mathcal{I}=\{\alpha=(\alpha_1,\cdots, \alpha_n)\in \N^n: \alpha_n \text{ even}\}$. The family $\{H_\alpha\}_{\alpha\in \mathcal{I}}$ forms an orthonormal basis of the space $\{v\in L^2_\mu(\R^n): v(y',y_n)=v(y',-y_n)\}$. They are eigenmodes for the Ornstein-Uhlenbeck operator:
\begin{align}\label{eq:equ_H}
(-\Delta_y+ y\cdot \nabla_y )H_\alpha = |\alpha|H_\alpha \text{ in } \R^n,\qquad \p_n H_\alpha=0 \text{ on }\{y_n=0\}.
\end{align}
Given $v\in \mathcal{E}_G(S_1)$, $v$ even in $y_n$, let 
\begin{align*}
V(y,t):=(\sqrt{-t})^{-\kappa} v(y\sqrt{-2t}, t),\qquad (y,t)\in \R^n\times \R_-.
\end{align*}
Then $|\nabla_y V|,V\in L^2((-1,-1/4); L^2_\mu(\R^n))$. Furthermore, the Weiss energy can be written in terms of $V$ as 
\begin{align*}
W_\kappa(1,v)=\frac{1}{2}\int_{-1}^{-\frac{1}{4}}\int_{\R^n}|t|^{\kappa} \left(|\nabla_yV|^2 - \kappa V^2\right) \, d\mu  dt.
\end{align*} 
For almost every $t\in (-1,-1/4)$, we write
\begin{align*}
V(y,t)=\sum_{\alpha\in \mathcal{I}} b_\alpha(t) H_\alpha(y),\quad \text{ in }L^2_\mu(\R^n).
\end{align*}
Using \eqref{eq:equ_H}, $\{H_\alpha\}_{\alpha\in \mathcal{I}}$ are orthonormal, and integration by parts, we obtain
\begin{align}\label{eq:weiss_V}
W_\kappa(1,v)=\frac{1}{2}\sum_{\alpha\in \mathcal{I}}\left(|\alpha|-\kappa\right)\int_{-1}^{-\frac{1}{4}} |t|^{\kappa}| b_\alpha(t)|^2 \, dt. 
\end{align}
For $\alpha\in \mathcal{I}$, consider the homogeneous extension (with $b_\alpha(t)=\hat c_\alpha(\sqrt{-2t})^{|\alpha|}$)
 \begin{align*}
 q_\alpha(x,t):=\hat c_\alpha(\sqrt{-2t})^{|\alpha|}H_\alpha(x/\sqrt{-2t}),\qquad (x,t)\in \R^n\times \R_-,
 \end{align*}
  where  $\hat c_\alpha\in \R_+$ is chosen such that $(q_\alpha,q_{\alpha'})_G=\delta_{\alpha \alpha'}$, for any $\alpha, \alpha'\in \mathcal{I}$.
Then by \eqref{eq:equ_H}, $\{q_\alpha\}_{\alpha\in \mathcal{I}}$ are caloric and satisfy $\p_n q_\alpha=0$ on $\{x_n=0\}$. Spatial integration by parts yields
\begin{align}\label{eq:weiss_q}
\int_{A_1} |t|\nabla q_\alpha\cdot \nabla v G = \frac{|\alpha|}{2}\int_{A_1} q_\alpha v G,\qquad \forall v\in \mathcal{E}_G(S_1).
\end{align}
Let $\mathcal{Q}_j=\text{span}\{q_\alpha: |\alpha|=j,\quad \alpha\in \mathcal{I}\}$, $j\in \N$, and $\mathcal{Q}_{<\kappa}:= \bigoplus_{j<\kappa}\mathcal{Q}_j$. 
Given $v\in \mathcal{E}_G(S_1)$, we define projections of $v$ onto $\mathcal{Q}_{<\kappa}$ as 
$$p=\sum_{|\alpha|<\kappa} (v,p_\alpha)_G p_\alpha$$
The next lemma gives a lower bound of the Weiss energy in terms of modes less than $\kappa$ and the deviation of $v$ from being $\kappa$ homogeneous. 

\begin{lem}\label{lem:higher_modes}
Let $v, \nabla v, Zv\in L^2_G(A_1)$. Let $p\in \mathcal{Q}_{<\kappa}$ be the projection of $v$ in $\mathcal{Q}_{<\kappa}$ with respect to $(\cdot, \cdot )_G$. Then there is $C_\kappa>0$ such that
\begin{align*}
W_{\kappa}(1,v)\geq -C_\kappa \left(\|p\|_{L^2_G(A_1)}^2 + \|(Z-\kappa)v\|_{L^2_G(A_1)}^2\right).
\end{align*}
\end{lem}
\begin{proof}
Consider
\begin{align*}
V(y,t):=(\sqrt{-t})^{-\kappa} v(y\sqrt{-2t},t)=\sum_{\alpha\in \mathcal{I}}b_\alpha(t)H_\alpha(y).
\end{align*}
Then $(Z-\kappa)v=2(-t)^{\frac{\kappa}{2}+1}\p_tV$. We infer from $v, Zv\in L^2_G(A_1)$ that $\p_tV\in L^2((-1,-1/4); L^2_\mu(\R^n))$. Thus using Parseval's identity and \eqref{eq:weiss_V}, we obtain
\begin{align}
\|(Z-\kappa)v\|_{L^2_G(A_1)}^2 &=4\sum_{\alpha\in \mathcal{I}}\int_{-1}^{-\frac{1}{4}}|t|^{\kappa+2}|b'_\alpha(t)|^2\, dt\label{eq:Zk}\\
W_\kappa(1,v)&=\frac{1}{2}\sum_{\alpha\in \mathcal{I}}\left(|\alpha|-\kappa \right)\int_{-1}^{-\frac{1}{4}}|t|^\kappa | b_\alpha(t)|^2 \, dt. \notag
\end{align}
Using that $|\alpha|-\kappa\geq -\kappa$ and dropping the positive contributions from higher modes in the infinite sum of $W_\kappa(1,v)$, we can bound the Weiss energy from below
\begin{align}\label{eq:Wtildev}
W_\kappa(1,v)\geq -\frac{\kappa}{2}\sum_{|\alpha|<\kappa}\int_{-1}^{-\frac{1}{4}}|t|^\kappa |b_\alpha(t)|^2 \, dt.
\end{align}
Let $c_\alpha:=(v,p_\alpha)_G$. In terms of $b_\alpha$,
\begin{align*}
c_\alpha =\hat c_\alpha 2^{|\alpha|/2}\int_{-1}^{-\frac{1}{4}} |t|^{\frac{\kappa+|\alpha|}{2}} b_\alpha(t)\, dt. 
\end{align*}
Let $h(t):=\hat c_\alpha 2^{|\alpha|/2}|t|^{\frac{\kappa+|\alpha|}{2}}$, then, using $|t| \sim 1$ and $|\alpha| < \kappa$, we have $h(t) \in (C_{\kappa}^{-1},C_\kappa)$ for all $t \in (-1/4,1).$ By  the weighted Poincar\'e inequality with the weight $h(t)$  and $\bar c:= \int_{-1}^{-1/4}h(t) dt$, we get
\begin{align*}
\int_{-1}^{-\frac{1}{4}}h(t)|b_\alpha(t)-c_\alpha/\bar c |^2 \, dt\leq C_\kappa \int_{-1}^{-\frac{1}{4}} h(t) |b'_\alpha(t)|^2\, dt.
\end{align*}
Applying the above inequality to $|\alpha|<\kappa$ and using that $|t|\sim 1$ in $[-1,-1/4]$, we thus have
\begin{align*}
\sum_{|\alpha|<\kappa}\int_{-1}^{-\frac{1}{4}}|t|^{\kappa}|b_\alpha(t)|^2 \, dt&\leq C_\kappa \sum_{|\alpha|<\kappa} c_\alpha^2 + C_\kappa \sum_{|\alpha|<\kappa}\int_{-1}^{-\frac{1}{4}} |t|^{\kappa+2} |b'_\alpha(t)|^2 \, dt\\
&\stackrel{\eqref{eq:Zk}}{\leq} C_\kappa \|p\|_{L^2_G(A_1)}^2 + C_\kappa\|(Z-\kappa)v\|^2_{L^2_G(A_1)}.
\end{align*} 
Plugging the above estimate into \eqref{eq:Wtildev}, we obtain the desired inequality.
\end{proof}

\subsection{Lower bound of the Weiss energy}
\begin{lem}\label{lem:ealpha}
Let $u\in \mathcal{G}^{A,f}(S_1)$ and $u_r(x,t):=u(rx,r^2t)/r^\kappa$. For each $r$, let 
$c_\alpha(r):=(u_r,p_\alpha)_G$.
 Then for any multi-index $\alpha\in \mathcal{I}$ and $r\in (0,1)$
\begin{equation}\label{eq:ealpha}
rc'_\alpha(r)=(|\alpha|-\kappa)c_\alpha(r) + e_\alpha(r),
\end{equation}
where
\begin{equation}\label{eq:e_r}
\begin{split}
e_\alpha(r)
&=\int_{A_{1}}
\left((2t\nabla p_\alpha+xp_\alpha)\cdot(I_n-A_r)\nabla u_r+2tp_\alpha f_r\right)G
-\int_{A'_{1}}4tp_\alpha\partial_n^{A_r}u_rG, \\
A_r(x,t)&:=A(rx,r^2t),\quad f_{r}(x,t):=\frac{f(rx,r^2t)}{r^{\kappa-2}},\quad \p_n^{A_r} :=e_n\cdot A_r \nabla.
\end{split}
\end{equation}
\end{lem}
\begin{proof}
Note that $c_\alpha(r)=\int_{A_{1}}u_rp_\alpha G$ and that $r\frac{d}{dr}u_r =(Z-\kappa)u_r$. Then the desired identities follow from a direct computation and Lemma \ref{lem:Z}.
\end{proof}

In the next lemma we estimate the term $e_\alpha(r)$ coming from the nonlinearity:

\begin{lem}\label{lem:est_ealpha}
Let $e_\alpha(r)$, $\alpha\in \mathcal{I}$, be defined in \eqref{eq:ealpha}. Let $\kappa<s+1$. Set $e_\alpha(r)=e_{\alpha,1}(r)+e_{\alpha,2}(r)$, where
\begin{align*}
e_{\alpha,1}(r):=\int_{A_{1}}
\left((2t\nabla p_\alpha+xp_\alpha)\cdot(I_n-A_r)\nabla u_r+2tp_\alpha f_r\right)G,\qquad e_{\alpha, 2}(r):=-\int_{A'_{1}}4tp_\alpha\partial_n^{A_r}u_rG.
\end{align*}
Then for $\sigma$ as in \eqref{eq:parameter} and $r\in (0,r_0)$, we have
\begin{align}
\sum_{|\alpha|\leq \kappa}|e_{\alpha,1}(r)|&\leq C_\sigma r^{\sigma},\qquad
\sum_{|\alpha|<\kappa}|e_{\alpha,2}(r)|^2\leq C_{\kappa}\sum_{|\alpha|=\kappa} e_{\alpha,2}(r)^2, \notag \\
\sum_{|\alpha|\leq \kappa}e_{\alpha}(r)^2 &\leq C_{\kappa} \|(Z-\kappa)u_r\|_{L^2_G(A_{1})}^2 + C_\sigma r^{2\sigma}. \label{eq:e_alpha}
\end{align}
\end{lem}
\begin{proof}
The estimate of $e_{\alpha,1}$ follows from similar computations as in Proposition \ref{prop:diff_WM} using \eqref{eq:growth_f}, \eqref{eq:growth_u} and Proposition \ref{prop:H2est}. Since $p_\alpha$ is fixed polynomial with $\|p_\alpha\|_{L^2_G(A_1)}=1$, Cauchy-Schwarz and  $|A_r -I_n|\leq Cr^\gamma \omega^\gamma$ yield
\begin{align*}
|e_{\alpha, 1}(r)|\leq C_\alpha r^\gamma\left(\int \omega^\gamma |t||\nabla u_r|^2  G\right)^{1/2} + C_\alpha \left(\int |t|^2 |f_r|^2 G\right)^{1/2}.
\end{align*}
By Proposition \ref{prop:H2est},  \eqref{eq:growth_u} and \eqref{eq:growth_f} we get for any $N>1$ and $|\alpha|\leq \kappa$,
\begin{align*}
|e_{\alpha, 1}(r)|\leq C_{\alpha} \left(r^\gamma|\ln r|^2 + Fr^\eta +C_N r^N\right).
\end{align*}
This gives the desired estimate for $e_{\alpha,1}$ with $\sigma$ chosen in \eqref{eq:parameter}.
To estimate $e_{\alpha,2}$, we first consider the special caloric polynomial $\bar{p}_\kappa\in \mathcal{Q}_\kappa$ with boundary condition
\begin{align*}
\bar{p}_\kappa(x',0,t)= 2^\kappa|x'|^\kappa +(\sqrt{-2t})^\kappa,\quad \kappa=2m, \ m\in \N. 
\end{align*}
We refer to \cite[Lemma 4.3]{DGPT} for the existence of such polynomial.
By homogeneity and the bound $\bar{p}_\kappa\geq 2^{-\kappa/2}$ on $\{x_n=0\}$,  there is a constant $c_{\kappa, n}>0$ such that for any $p_\alpha$  with $|\alpha|<\kappa$,
\begin{align*}
\sup_{A'_{1}}\left|\frac{p_\alpha}{\bar{p}_\kappa}\right|\leq c_{\kappa}.
\end{align*}
Let $\alpha\in \mathcal{I}$ with $|\alpha|<\kappa$. We have
 \begin{align*}
 |e_{\alpha,2}(r)|\leq \sup_{A'_{1}}\left|\frac{p_\alpha}{\bar{p}_\kappa}\right|\int_{A'_{1}}4t \bar{p}_{\kappa} \p_n^{A_r} u_r G \leq c_{\kappa}\int_{A'_{1}}4t \bar{p}_{\kappa} \p_n^{A_r} u_r G,
 \end{align*}
where in the first inequality we have used $\p_n^{A_r} u_r\leq 0$ and $t\leq 0$ on $A'_1$. 
 Since $\bar{p}_\kappa\in \mathcal{Q}_\kappa$, we can write $\bar{p}_\kappa=\sum_{|\beta|=\kappa} \tilde{c}_\beta p_\beta$ for some $\tilde{c}_\beta$ depending on $\kappa,n$. Therefore, by  Cauchy-Schwarz and the definition of $e_{\beta,2}$ we  obtain
 \begin{align*}
 |e_{\alpha,2}(r)|^2&\leq c_{\kappa}\left(\int_{A'_{1}}t\sum_{|\beta|=\kappa}\tilde{c}_\beta p_\beta \p_n u_r G \right)^{2}\leq \tilde{c}_{\kappa}\sum_{|\beta|=\kappa}e_{\beta,2}(r)^2,\quad \forall \alpha\in \mathcal{I},\ |\alpha|<\kappa.
\end{align*}  
This gives the desired estimate for $e_{\alpha,2}$.

Finally, by Cauchy-Schwarz and the estimate for $e_{\alpha, 1}$ and $e_{\alpha, 2}$, 
\begin{align}
\sum_{|\alpha|\leq \kappa} e_\alpha(r)^2 \leq C_{\kappa} \sum_{|\alpha|=\kappa} e_{\alpha}(r)^2 + C_\sigma r^{2\sigma}.
\end{align}
For $|\alpha|=\kappa$, Lemma \ref{lem:ealpha} gives 
$e_\alpha(r)=rc'_\alpha(r)=((Z-\kappa)u_r,p_\alpha)_G$.
Hence by Bessel's inequality,
\begin{align*}
\sum_{|\alpha|=\kappa}e_\alpha(r)^2 \leq \|(Z-\kappa)u_r\|_{L^2_G(A_1)}^2.
\end{align*}
Combining the above two estimates we obtain \eqref{eq:e_alpha}.
\end{proof}

We are ready to prove the main proposition of the section. 

\begin{prop}\label{prop:epi_neg}
Let $u\in \mathcal{G}^{A,f}(S_1)$. Let $(0,0)\in \Gamma_u^\ast$ with vanishing order $\kappa =2m<s+1$, $m\in N_+$. Let $u_r:=u(r\cdot, r^2 \cdot)/r^{\kappa}$. Then for each $\sigma$ as in \eqref{eq:parameter}, there exist nonnegative constants $C_\sigma$, $C_{n,\kappa}$ and $c_0=c_0(n,\kappa)>0$ such that for almost every $r\in (0,r_0)$
\begin{align}
W_\kappa(r,u)&\geq -C_{n,\kappa}\|(Z-\kappa)u_r\|^2_{L^2_G(A_1)}-C_\sigma r^{2\sigma},\label{eq:lower_W}\\
r\frac{d}{dr}W_\kappa(r,u)+ c_0 W_\kappa(r,u)&\geq -C_\sigma r^{2\sigma}.\label{eq:lower_dW}
\end{align}
\end{prop}
\begin{proof}
For each $r$ we apply Lemma \ref{lem:higher_modes} to $u_r$ and obtain with $c_\alpha(r)=(u_r,p_\alpha)_G$ that
\begin{align*}
W_\kappa(1,u_r)\geq -C_\kappa \sum_{|\alpha|<\kappa} c_\alpha(r)^2 - C_\kappa \|(Z-\kappa)u_r\|_{L^2_G(A_1)}^2.
\end{align*} 
By \eqref{eq:ealpha} and that $r\frac{d}{dr}u_r=(Z-\kappa)u_r$, we have for all $\alpha\in \N^n$, 
\begin{align*}
(\kappa-|\alpha|)c_\alpha(r)=-rc'_\alpha(r)+e_\alpha(r)=-((Z-\kappa)u_r,p_\alpha)_G+e_\alpha(r).
\end{align*}
Thus using Bessel's inequality, $-\kappa\leq |\alpha|-\kappa\leq -1$, and \eqref{eq:e_alpha}, we have
\begin{align*}
\sum_{|\alpha|<\kappa}c_\alpha(r)^2 &\leq \|(Z-\kappa)u_r\|_{L^2_G(A_1)}^2 +\sum_{|\alpha|<\kappa} e_\alpha(r)^2\leq C_{n,\kappa}\|(Z-\kappa)u_r\|_{L^2_G(A_1)}^2 + C_\sigma r^{2\sigma}. 
\end{align*}
This gives the claimed lower bound in \eqref{eq:lower_W}. Adding $c_0W(1,u_r)$ to \eqref{eq:dW} with $c_0=c_0(n,\kappa)>0$ small such that $\frac12-c_0C_{n,\kappa}>0$, we thus obtain \eqref{eq:lower_dW}.
\end{proof}

An immediate corollary of Proposition \ref{prop:epi_neg} is the lower bound of the Weiss energy:

\begin{cor}\label{cor:weiss_neg}
Let $u\in \mathcal{G}^{A,f}(S_1)$. Let $(0,0)\in \Gamma^{\ast}_u$ with vanishing order $\kappa=2m<s+1$. Then
\begin{align*}
W_\kappa(r,u)\geq -C_\sigma r^{2\sigma},\qquad \forall r\in (0,r_0).
\end{align*}
\end{cor}
\begin{proof}
It follows from Proposition \ref{prop:H2est} with $\ell=0$ and the almost optimal growth estimate \eqref{eq:growth_u} that 
$W_\kappa (r,u)\leq C(1+|\ln r|^4)$ for $r\in (0,r_0)$. We infer from \eqref{eq:lower_dW} that 
\begin{align*}
\frac{d}{dr}(r^{c_0}W_\kappa(r,u))\geq -C_\sigma r^{2\sigma+c_0-1}.
\end{align*}
Thus integrating the above inequality  from $0$ to $r$, and using that $r^{c_0}W_{\kappa}(r,u)\rightarrow 0$ as $r\rightarrow 0$, which follows from the upper bound of $W_\kappa(r,u)$, we obtain the desired lower bound. 
\end{proof}

Combining \eqref{eq:lower_W} and \eqref{eq:dM}, we obtain the almost monotonicity of Monneau's functional. 
\begin{cor}\label{prop:Monneau}
Let $u\in \mathcal{G}^{A,f}(S_1)$. Let $(0,0)\in \Gamma^{\ast}_u$ with vanishing order $\kappa=2m<s+1$. Let $q\in \mathcal{Q}_\kappa$ with  $q\geq 0$ on $\{x_n=0\}$.  Then 
\begin{align*}
\frac{d}{dr} M_\kappa(r,u,q)\geq -C_{\kappa,\sigma,q} r^{\sigma-1},\quad \forall r\in (0,r_0).
\end{align*}
 In particular, the function
$r\mapsto M_\kappa(r,u,q)+ C_{\kappa,\sigma, q}r^{\sigma}$
is monotonically nondecreasing for $r\in (0,r_0)$, and $M_\kappa(0+, u,q)$ exists. 
\end{cor}

\section{Structure of the singular set}\label{sec:sing_set}
\subsection{Uniqueness of blow-ups}
Using Monneau's monotonicity formula we can obtain the nondegeneracy, optimal growth, as well as the uniqueness of the blow-ups at the singular points. 

\begin{lem}[Nondegeneracy]\label{lem:nondeg}
Let $u\in \mathcal{G}^{A,f}(S_1)$. Let $(0,0)\in \Gamma^\ast_{u}$ with vanishing order $\kappa=2m<1+s$. Then there are $c=c_u>0$ and $r_u>0$ such that 
\begin{align*}
H_u(r)\geq cr^{2\kappa},\quad \text{for any } 0<r<r_u.
\end{align*}
\end{lem}
\begin{proof}
Assuming the contrary, then there exists a sequence $r_j\rightarrow 0$ such that 
\begin{align}\label{eq:contra_H}
H_u(r_j)=o(r_j^{2\kappa}) \text{ as }j\rightarrow \infty.
\end{align}
By Proposition \ref{prop:compactness} and Proposition \ref{prop:Charc} (ii), after passing to a subsequence 
$U_{r_j}\rightarrow q_\kappa$
strongly in $L^2_G(S_R)$, where $U_r(x,t):=u(rx,r^2t)/H_u(r)^{1/2}$ and $q_\kappa\in \mathcal{Q}_\kappa$ with $\int q_\kappa ^2G=1$. 
 By Corollary \ref{prop:Monneau} and \eqref{eq:contra_H}, we have
\begin{align*}
M_\kappa(0+, u, q_\kappa)= \int q_\kappa ^2 G  \leq C_\sigma r^{\sigma}+\int (U_r\frac{\sqrt{H_u(r)}}{r^\kappa}-q_\kappa)^2 G,\quad \forall r\in (0,r_0).
\end{align*}
Here and in the sequel, we omit the integration domain $A_{1}$ when it is clear from context.  Expanding the square and using $\int q_\kappa ^2G=1$, we obtain
\begin{align}\label{eq:M2}
\int \left(U_r^2\frac{H_u(r)}{r^{2\kappa}} - 2U_rq_\kappa\frac{\sqrt{H_u(r)}}{r^\kappa}\right)G \ dxdt \geq -C_\sigma r^{\sigma},\quad \forall r\in (0,r_0). 
\end{align}
By \eqref{eq:nondeg_u} with $\epsilon=\sigma/2$, and multiplying \eqref{eq:M2} by $r^\kappa/\sqrt{H_u(r)}$ gives for $0<r<r_u$, 
\begin{align*}
 \int \left( U_r^2\frac{\sqrt{H_u(r)}}{r^\kappa} - 2U_rq_\kappa \right)G \geq -C_\sigma r^{3\sigma/4}. 
 \end{align*}
  Taking $r=r_j\rightarrow 0$, using \eqref{eq:contra_H} and the strong $L^2_G$ convergence $u_{r_j}\to q_\kappa$, yields 
  \begin{align*}
  -2\int q_\kappa^2G \geq 0,
  \end{align*}
   which contradicts $\int q_\kappa ^2G=1$.
\end{proof}

\begin{lem}[Optimal growth]\label{lem:growth}
Let $u\in \mathcal{G}^{A,f}(S_1)$. Let $(0,0)\in \Gamma^\ast_{u}$ with vanishing order $\kappa=2m<1+s$. Then there is $C>0$ such that 
\begin{align*}
H_u(r)\leq Cr^{2\kappa},\quad \text{for any } r\in (0,1).
\end{align*}
\end{lem}
\begin{proof}
Take $q=0$ in Monneau's functional. Then $M_\kappa(r,u,0)=H_u(r)/r^{2\kappa}$. We infer from Corollary \ref{prop:Monneau} and \eqref{eq:growth_u} that 
\begin{align*}
\frac{H_u(r)}{r^{2\kappa}}\leq \frac{H_u(r_0)}{r_0^{2\kappa}}+C_{\kappa, \sigma}r_0^{\sigma}\leq C(1+|\ln r_0|^4) + C_{\kappa,\sigma}r_0^{\sigma}. 
\end{align*}
For $r\in [r_0,1)$, using the Gaussian bound $0<G\leq C r^{-n}$ in $A_r$ we have
\begin{align*}
    H_u(r)\leq Cr^{-n-2}\|u\|_{L^2(S_1)}^2 \leq Cr_0^{-n-2-2\kappa}\|u\|_{L^2(S_1)}^2 r^{2\kappa}.
\end{align*}
Recall the dependence of $r_0$ in Remark \ref{rmk:generalization}, this gives the desired optimal growth estimate. 
\end{proof}

\begin{prop}[Uniqueness of blow-ups]
Let $u\in \mathcal{G}^{A,f}(S_1)$. Let $(0,0)\in \Gamma_u^\ast$ with vanishing order $\kappa=2m<1+s$, $m\in \N_+$. Then there is a unique blow-up limit $q\in \mathcal{Q}_\kappa$ such that
\begin{align*}
u_r(x,t):=\frac{u(rx,r^2t)}{r^\kappa}\rightarrow q(x,t).
\end{align*}
\end{prop}
\begin{proof}
By Lemma \ref{lem:nondeg} and Lemma \ref{lem:growth}, for some $r_u>0$ and $c,C>0$,
\begin{align*}
cr^{2\kappa}\leq H_u(r)\leq Cr^{2\kappa},\quad \forall r\in (0,r_u).
\end{align*}
This together with Proposition \ref{prop:compactness} and Proposition \ref{prop:Charc} yields that along a sequence $r_j\rightarrow 0$, we have $u_{r_j}\rightarrow q_\kappa$ in $L^2_G(A_1)$ for some $q_\kappa\in \mathcal{Q}_\kappa$. Assume that along another sequence $\tilde{r}_j\rightarrow 0$ we have $u_{\tilde{r}_j}\rightarrow \tilde{q}_k\in \mathcal{Q}_k$. Then by Corollary \ref{prop:Monneau},
\begin{align*}
\int_{A_1}|\tilde{q}_\kappa-q_\kappa|^2 G& = \lim_{\tilde{r}_j\rightarrow 0}M_\kappa(\tilde{r}_j, u,q_\kappa) = M_\kappa(0+,u, q_\kappa) =\lim_{r_j\rightarrow 0}M_\kappa(r_j,u,q_\kappa) =\lim_{r_j\rightarrow 0}\int|u_{r_j}-q_\kappa|^2 G=0.
\end{align*}
This shows the uniqueness of the blow-up limit.
\end{proof}

\subsection{Continuous dependence on the blow-ups and fine structure of the singular set.}
In this section we go back to the local solution $u$, and show continuous dependence on the blow-ups at singular points.

Let $u:Q_1^+\rightarrow \R$ be a solution to the parabolic Signorini problem \eqref{eq:Signorini_main}--\eqref{eq:Signorini_bdry} with the obstacle $\psi$. At each singular point $(x_0,t_0)$, we consider the change of variable
\begin{equation}\label{eq:tilde_u}
\begin{split}
(x,t)&\mapsto (y,\tau),\quad x=x_0 + A(x_0,t_0)^{1/2} y,\quad t=t_0+\tau\\
\widetilde{u}^{(x_0,t_0)}(y,\tau)&:=u(x_0 + A(x_0,t_0)^{1/2} y, t_0+\tau)
\end{split}
\end{equation}
The off-diagonal assumption \eqref{eq:off_diagonal} ensures that such change of variable preserves the thin space and the upper half space. Then $\widetilde{u}^{(x_0,t_0)}$ solves the Signorini problem with coefficient $\tilde{A}^{(x_0,t_0)}(0,0)=I_n$. Let $u^{(x_0,t_0)}$ be the zero-obstacle reduction in Proposition \ref{prop:reduction} for $\tilde{u}^{(x_0,t_0)}$. We further extend $u^{(x_0,t_0)}$ to a global solution $u^{(x_0,t_0)}\zeta\in \mathcal{G}^{A,f}$ using the spatial cut-off $\zeta$ defined in Section \ref{sec:global}. We define the vanishing order of $u$ at $(x_0,t_0)$ by 
\begin{align*}
    \kappa_{(x_0,t_0)}:=\limsup_{r\rightarrow 0+}\frac{\ln H_{u^{(x_0,t_0)}\zeta}(r)^{1/2}}{\ln r}.
\end{align*}
This definition is independent of the cut-off $\zeta$, because the contribution from the cut-off $\zeta$ is supported in $|x|\geq 1/2$, which decays faster than any power of $r$ by the decay of $G$.

For $\kappa<s+1$, $\kappa=2m$ with $m\in \N_+$, we define
\begin{align*}
    \Sigma_\kappa(u):=\{(x_0,t_0)\in \Gamma_u: \kappa_{(x_0,t_0)}=\kappa\}
\end{align*}
to be the collection of the free boundary points with vanishing order $\kappa$. By Proposition \ref{prop:Charc}, $\Sigma_{\kappa}(u)$ is the collection of the singular points with vanishing order $\kappa$.

\begin{prop}\label{prop:cont_dep}
Let $u:Q_1^+\rightarrow \R$ be a solution to the parabolic Signorini problem \eqref{eq:Signorini_main}--\eqref{eq:Signorini_bdry} with the obstacle $\psi$. Assume $A$ and $\psi$ satisfy \eqref{ass:zero_obstacle} or \eqref{ass:nonzero_obstacle}. Let $\kappa=2m<s+1$. For each  $(x_0,t_0)\in \Sigma_\kappa(u)$, let $u^{(x_0,t_0)}$ be the zero-obstacle reduction in Proposition \ref{prop:reduction} for the solution $\widetilde{u}^{(x_0,t_0)}$ defined in \eqref{eq:tilde_u}, and let $p^{(x_0,t_0)}$ be the unique $\kappa$-homogeneous blow-up. Then
\begin{align*}
\Sigma_\kappa\ni (x_0,t_0)\mapsto p^{(x_0,t_0)} \in \mathcal{Q}_\kappa
\end{align*}
is continuous. Moreover, for each compact set $K\subset \Sigma_\kappa(u)$, there exist $r_K>0$ and a modulus of continuity $\omega_K$ with $\omega_K(0+)=0$, such that 
\begin{align*}
\left|u^{(x_0,t_0)}(y,\tau)-p^{(x_0,t_0)}(y,\tau)\right|\leq \omega_K(\rho)\rho(y,\tau)^\kappa
\end{align*}
for every $(x_0,t_0)\in K$, $\rho(y,\tau)\leq r_K$ and $\tau\leq 0$.
\end{prop}
The proof follows along same lines as \cite[Theorem 14.4]{DGPT} using the almost monotonicity of the Monneau functional and its continuous dependence on the base points at each scale. We do not repeat here.

Write
\begin{align*}
P^{(x_0,t_0)}(x,\tau):=p^{(x_0,t_0)}(A(x_0,t_0)^{-1/2}x, \tau).
\end{align*}
Since the change of variable preserves the trace $h:=u-\psi$, Proposition \ref{prop:cont_dep} yields
\begin{align*}
h(x_0+x',t_0+\tau )=P^{(x_0,t_0)}(x',\tau)+ o( (|x'|+|\tau|^{1/2})^{\kappa}),\quad \tau\leq 0
\end{align*}
holds uniformly for $(x_0,t_0)\in K$, $K\subset \Sigma_{\kappa}(u)$ is compact. Furthermore, $(x_0,t_0)\mapsto P^{(x_0,t_0)}$ is continuous. Thus one can apply the Whitney extension theorem in \cite[Lemma 14.5]{DGPT} to obtain the fine structure of the singular set. More precisely, define the spatial spine
\begin{align}\label{eq:stratum}
L_{(x_0,t_0)}:=\{\xi'\in \R^{n-1}: \xi'\cdot \nabla_{x'} P^{(x_0,t_0)}(x',0,\tau)\equiv 0\},\quad \Sigma_{\kappa}^d(u):=\{(x,t)\in \Sigma_\kappa(u): \text{dim}L_{(x,t)}=d\}. 
\end{align}
Then for $0\leq d\leq n-2$, the stratum $\Sigma_{\kappa}^d(u)$ is covered by countably many $(d+1)$-dimensional space-like $C^{0,1}$ manifolds. When $d=n-1$, $P^{(x_0,t_0)}$ is independent of $\xi'$, and $\Sigma_{\kappa}^{n-1}(u)$ is covered by countably many $(n-1)$-dimensional time-like $C^1$-manifolds.

\section*{Declaration on AI}
During the revision of this manuscript, the authors used ChatGPT for language editing, to improve the exposition of Lemma 2.1, and to check certain computations in Section 4.1 for potential computational errors. The tool was not used to discover results, formulate statements, or generate original proofs. The mathematical problems, ideas, results, and arguments are exclusively the work of the authors, who assume full responsibility for the manuscript.

\section*{Acknowledgement}
V.A. was partially supported by the Academy of Finland through grant No. 347550. This work was initiated during V.A.'s visit to RWTH Aachen University in October 2024. He gratefully acknowledges the Centre's gracious hospitality and the warm working environment. W.S. acknowledges funding by the Deutsche Forschungsgemeinschaft (DFG, German Research Foundation) -- Project number 442047500 through the Collaborative Research Center ``Sparsity and Singular Structures'' (CRC 1481).

\bibliography{final}
\bibliographystyle{abbrv}

\end{document}